\documentclass[11pt,reqno,a4paper]{amsart}
\usepackage[T1]{fontenc}
\usepackage{fbb}
\usepackage{amsmath,amssymb,amsthm}
\usepackage[top=2.5cm,bottom=2.4cm,left=2.6cm,right=2.6cm,headsep=0.2in]{geometry}
\usepackage{fancyhdr,microtype}
\usepackage[hidelinks]{hyperref}

\fancypagestyle{firstpage}{\fancyhf{}}
\newtheorem{theorem}{Theorem}[section]
\newtheorem{lemma}[theorem]{Lemma}
\newtheorem{corollary}[theorem]{Corollary}
\newcommand{\T}{\mathbb T}
\newcommand{\Z}{\mathbb Z}
\newcommand{\C}{\mathbb C}
\newcommand{\Area}{\operatorname{Area}}
\newcommand{\R}{\mathbb R}
\newcommand{\HH}{\mathbb H}
\newcommand{\Sph}{\mathbb S}
\newcommand{\Hess}{\operatorname{Hess}}
\newcommand{\dd}{\,\mathrm d}
\title{Symmetry and rigidity of first eigenspaces}
\date{}
\author{Mayukh Mukherjee}

\begin{document}
\begin{abstract}
We study how the first eigenspace of a weighted Laplacian changes when the weight is moved by isometries. If the eigenspace contains functions whose squares sum to one, its orbit has dimension at most two, and at most one if these functions span a space of dimension at least four. A two-dimensional orbit gives a harmonic morphism to the two-sphere. In that case we determine the maximizing weights and recover the fibers of the resulting sphere quotient from common nodal sets. On a compact homogeneous manifold the constant weight maximizes the first eigenvalue at fixed mass if a compact connected group acts transitively by isometries and its commutator acts nontrivially on the unweighted first eigenspace. On a flat two-torus we answer a question of Morozov about maximizing the first eigenvalue at fixed area in a conformal class. The translation group cannot act transitively by rotations on the two-sphere, so a maximizing metric admits a circle of translations. In the classes where the flat metric is not maximizing, the winding of two first eigenfunctions identifies the maximizer up to translation.
\end{abstract}
\maketitle
\thispagestyle{firstpage}

\section{Introduction}

Let $(M,g)$ be a closed connected Riemannian manifold, with volume element $\dd x$. Given a smooth nonnegative weight $\rho$ of positive mass, let $\lambda=\lambda_1(g,\rho)$ be the first positive eigenvalue of
\[
 -\Delta_g f=\lambda\rho f.
\]
Write $\mathcal E_\rho$ for its eigenspace. Eigenspaces and eigenfunctions are real unless otherwise indicated. Let a compact Lie group $G$ act on $M$ by isometries. Moving $\rho$ by an element of $G$ preserves the eigenvalues, but it can change the eigenfunctions. If two weights at the same positive eigenvalue have an eigenfunction $f$ in common, subtraction of the equations gives $(\rho-\widetilde\rho)f=0$. Unique continuation makes the complement of the nodal set of $f$ dense, so the weights agree. Thus
\begin{equation}\label{eq:stabilizers}
 \operatorname{Stab}_G(\mathcal E_\rho)=\operatorname{Stab}_G(\rho).
\end{equation}
On a flat torus, for instance, a weight with a unique maximum has a translation orbit of full dimension.

We ask how large this orbit can be if $\mathcal E_\rho$ contains functions $u_1,\ldots,u_N$ whose squares sum to one. On a surface the weight is the conformal factor of the metric $\rho g$ wherever $\rho>0$. Such families arise at conformal maximizers of the first eigenvalue, as in the work of Nadirashvili and of El Soufi and Ilias \cite{Nadirashvili,ElSoufiIlias}. For the higher-dimensional weighted problem see Karpukhin and Stern \cite[Theorem~1.5]{KarpukhinStern}. Applying the Laplacian to $\sum_i u_i^2=1$ gives
\[
 \lambda\rho=\sum_i|du_i|^2.
\]
The functions therefore determine both the normalized weight $e=\lambda\rho$ and a map $U=(u_1,\ldots,u_N)$ to the unit sphere. We call $U$ a \emph{first eigenmap}, or a $\lambda_1$-harmonic map in El Soufi's terminology \cite[Definition~4.1]{ElSoufiHarmonic}. After an orthogonal change of coordinates we discard zero components so the remaining ones are independent. We have $-\Delta_g U=eU$. Put $E=\int_M e\dd x$. To compare $U$ with its translates we use Hersch's centering argument \cite{Hersch}. We compose a translate with a conformal automorphism of the sphere to give its coordinates weighted mean zero. Their energy is controlled by the first-eigenvalue inequality
\begin{equation}\label{eq:variance}
 \int_M |df|^2\dd x\geq
 \int_M ef^2\dd x-E^{-1}\left(\int_M ef\dd x\right)^2
 \qquad (f\in H^1(M)).
\end{equation}
For the weight $e$ the first positive eigenvalue is one. The operator $-\Delta_g-e$ has kernel $\mathcal E_\rho$ and exactly one negative eigenvalue, since its quadratic form is negative on constants and nonnegative on functions of weighted mean zero. For a family with weighted mean zero and square sum one, summing \eqref{eq:variance} bounds the total Dirichlet energy below by $E$. El Soufi used a related comparison for first eigenmaps \cite[Proposition~4.5]{ElSoufiHarmonic}.

\begin{theorem}\label{thm:main}
Let a compact Lie group $G$ act by isometries on a closed connected Riemannian manifold $(M,g)$, and let $\rho$ be a smooth nonnegative weight of positive mass. Suppose that the first positive eigenspace $\mathcal E_\rho$ of $-\Delta_g f=\lambda\rho f$ contains linearly independent functions $u_1,\ldots,u_N$ with $\sum_{i=1}^N u_i^2=1$. Let $K$ be the stabilizer of $\mathcal E_\rho$ in $G$. Then $\dim(G/K)\leq2$, and $\dim(G/K)\leq1$ if $N\geq4$. If $\dim(G/K)=2$, then $N=3$ and $U=(u_1,u_2,u_3):M\to\Sph^2$ is a harmonic morphism, that is, it pulls back local harmonic functions to harmonic functions. In this case $\rho$ maximizes $\lambda_1(g,\beta)\int_M\beta\dd x$ over all smooth nonnegative weights $\beta$ of positive mass.
\end{theorem}

One motivation came from earlier work on common zeros. Gichev \cite{Gichev} showed that a pair of eigenfunctions at the same positive eigenvalue with no common zero forces nontrivial first real cohomology on a closed orientable manifold. He also proved a converse on homogeneous spaces with a circle quotient. For such a pair $u,v$ on a closed manifold, Donnelly \cite{Donnelly} identified a nonzero cohomology class given by the phase $(u+iv)/|u+iv|$. See Schwartzman \cite{Schwartzman} for the related question for Schr\"odinger operators. In \cite[Section~5]{MukherjeeSahaPreprint}, we considered the common-zero question for Dirichlet and Neumann eigenfunctions on bounded Euclidean domains. For the Neumann problem we adapted Donnelly's winding argument. In the same appendix we used the planar rotation field, which commutes with the Laplacian, to bound the multiplicity of the second Dirichlet eigenvalue on certain domains. Here, differentiation along a Killing field also brings in the derivative of the weight. We use \eqref{eq:variance} to detect the infinitesimal isometries that preserve it.

Gichev also suggested, in connection with the Hopf map on the round three-sphere, that an equivariant map to the two-sphere might play a role for triples of eigenfunctions without a common zero on homogeneous spaces. The Hopf coordinates belong to a higher eigenspace there. Here we assume that the functions are first eigenfunctions whose squares sum to one. When their full eigenspace has a two-dimensional orbit under a connected group of isometries, Theorem~\ref{thm:main} already implies that the weight is maximizing, and Theorem~\ref{thm:maximizing-ball} gives an equivariant sphere quotient. If $\dim M>2$, the maximizing weights of fixed mass form a closed ball of M\"obius parameters. In its interior all first eigenfunctions come from the sphere. At its boundary further first eigenfunctions vary along the fibers. The common zero set of any two independent functions in the spherical three-dimensional subspace consists of two connected fibers, and varying the pair recovers all the fibers (Corollary~\ref{cor:nodal-fibers}).

For a harmonic map $U$ to the round sphere with metric $g_{\rm rd}$, El Soufi proved that no conformal automorphism of the target raises its energy if the stress-energy tensor $\tfrac12|dU|^2g-U^*g_{\rm rd}$ is nonnegative \cite[Theorem~3.1]{ElSoufiHarmonic}. For a first eigenmap with this property he also obtained invariance of the energy density under domain isometries if the tensor is positive definite somewhere, or if the map is an immersion whose image is not an equatorial sphere \cite[Remark~4.7]{ElSoufiHarmonic}. The nonnegativity hypothesis can fail in our torus application. On nonsquare rectangular tori sufficiently close to the square, Morozov exhibits a conformal transformation of the target that increases the energy of his candidate map \cite[Section~9.1]{Morozov}.

For $N\geq4$, the conformal variations in the proof of El Soufi's index estimate \cite[Theorem~2.4]{ElSoufiHarmonic} give at least $N-2$ negative directions at the identity when the image of $U$ spans $\R^N$. We prove this Hessian bound at every point of the family of target variations, without a sign assumption on the stress-energy tensor. To see where this is needed, suppose $2\leq d=\dim(G/K)<N$. The estimate at the identity gives a small $(N-d)$-disk on which the energy decreases away from its center. The estimate on the whole family allows us to complete this disk to a sphere without introducing any further zeros of the mean for any translate of $U$. On the product of $G/K$ with this sphere the mean then has exactly one regular zero. This contradicts the degree formula modulo two.

The Hessian estimate also answers a different question. On a compact homogeneous manifold, can one increase the first eigenvalue by redistributing a fixed mass? The upper bound below is known on compact isotropy-irreducible homogeneous spaces of dimension at least two from the second-eigenvalue inequality of El Soufi and Ilias \cite{ElSoufiIliasSchrodinger}. We use the action on the ordinary first eigenspace, by which we mean the first positive eigenspace of $-\Delta_g$ for the constant weight $1$.

\begin{theorem}\label{thm:homogeneous}
Let a compact connected Lie group $G$ act transitively by isometries on a closed Riemannian manifold $(M,g)$. Suppose the commutator subgroup $G'$ acts nontrivially on the ordinary first eigenspace. Then
\[
 \sup_{\beta}\lambda_1(g,\beta)\int_M\beta\dd x
 =\lambda_1(g)\operatorname{Vol}(M,g),
\]
where the supremum is over smooth nonnegative weights of positive mass. If the ordinary first eigenspace has dimension at least four, only the constant weights attain this bound. If a maximizing weight is nonconstant, the ordinary first eigenspace has dimension three and the weight, up to a constant factor, is the pullback of a M\"obius area Jacobian by a $G$-equivariant Riemannian submersion to a round two-sphere.
\end{theorem}

The assumption is automatic when $G$ is semisimple, but it does not exclude circle modes. For example, the product of the unit round three-sphere and the circle of radius $1/\sqrt{3}$ has ordinary first eigenvalue $3$. Its first eigenspace contains the four spherical modes and the two circle modes. The former suffice to force a constant maximizing weight. No compact connected semisimple group can act transitively on this product, since any such homogeneous space has finite fundamental group.

The nonconstant alternative in Theorem~\ref{thm:homogeneous} occurs on Berger three-spheres. If the Hopf fibers are shortened to less than $1/\sqrt6$ of their round length, with horizontal lengths fixed, the three Hopf coordinates span the ordinary first eigenspace. Theorem~\ref{thm:berger-threshold} shows that the maximizing weights of mean one are the pullbacks of M\"obius area Jacobians with parameters in a closed ball. Base rotations identify parameters of the same radius, and the maximum of the weight distinguishes the radii. Up to isometry the family is a closed interval.

Our last application concerns the first eigenvalue in a conformal class on a two-torus. Write
\[
 \T_{a,b}=\R^2/\bigl(\Z(1,0)+\Z(a,b)\bigr),\qquad
 0\leq a\leq\tfrac12,\quad b>0,\quad a^2+b^2\geq1,
\]
and let $g_{a,b}$ be its flat metric. These parameters represent all conformal classes up to conformal diffeomorphism, allowing reversal of orientation. Put
\[
 \Lambda_1([g])=\sup_{\widehat g\in[g]}
                  \lambda_1(\widehat g)\Area(\widehat g),
\]
where the supremum is over smooth metrics and $\lambda_1$ denotes the first positive eigenvalue.

When $a^2+b^2=1$, the flat metric is the unique maximizer up to scale \cite[Corollary~2.1]{EIR}. When $a^2+b^2>1$, the flat metric is not maximizing \cite{Kar}. Morozov constructed a nonflat critical metric $g_{a,b}^{1,1,0}$ in each such class and conjectured that it maximizes $\lambda_1\Area$ in its conformal class \cite[Conjecture~1.1]{Morozov}. On rectangular tori ($a=0$, $b>1$), he identified any maximizer whose conformal factor depends on just one of the two standard coordinates. His proof reduces the Fourier modes and then uses a spectral index bound to select the metric in his family \cite[Theorem~2]{Morozov}. The following theorem proves Morozov's conjecture and gives uniqueness up to translation and scale.

\begin{theorem}\label{thm:torus}
If $a^2+b^2>1$, then
\[
 \Lambda_1([g_{a,b}])
 =\lambda_1(g_{a,b}^{1,1,0})\Area(g_{a,b}^{1,1,0}).
\]
The supremum is attained by a smooth metric, and every maximizer is a translate and a constant multiple of $g_{a,b}^{1,1,0}$.
\end{theorem}

The translation group of a flat torus is abelian, so it cannot act transitively by rotations on the sphere quotient of Theorem~\ref{thm:maximizing-ball}. This rules out a two-dimensional translation orbit in every dimension (\hyperlink{theorem.5.2}{Corollary~5.2}). For Theorem~\ref{thm:torus} there is also a direct route. By Lemma~\ref{lem:smallrank}, a nonconstant weight on a flat two-torus requires at least four linearly independent first eigenfunctions to express one as a sum of squares. Theorem~\ref{thm:main} then gives a circle of translations preserving the maximizing weight. Strict improvement over the flat metric shows that this circle is horizontal. On skew tori the Fourier coefficients satisfy twisted boundary conditions, and Lemma~\ref{lem:compress} gives the reduction to four real functions in this case as well. Some translations in the circle move the nodal set of a first eigenfunction. Two other first eigenfunctions, fixed by the circle, have no common zero. By Courant's theorem their phase has degree $1$ or $-1$ on the quotient circle. The absolute degree is the integer $p$ in Morozov's family, so $p=1$.

\section{Proof of the eigenspace orbit bound}\label{sec:orbit-proof}

By \eqref{eq:stabilizers}, it suffices to bound the orbit of $e=\lambda\rho$. It is enough to consider connected $G$, since replacing $G$ by its identity component does not change the dimension of the orbit.

We will use the quadratic form of the Schr\"odinger operator $-\Delta_g-e$:
\[
 q_e(f)=\int_M\bigl(|df|^2-ef^2\bigr)\dd x .
\]
It has exactly one negative direction in the sense of the min-max principle. Indeed, $q_e(1)<0$, and \eqref{eq:variance} makes $q_e$ nonnegative on the hyperplane of functions with weighted mean zero. Its kernel as an operator is the weighted first eigenspace. This is the spectral information used both when we center test functions and when we differentiate along the orbit.

\subsection{Centering the test functions}
Use the ball model of $\HH^N$, with center $o$, hyperbolic metric $h$, and boundary $\Sph^{N-1}$. For a point $v\in\HH^N$ with ball coordinate $w$, define
\[
 A_v(z)=\frac{(1-|w|^2)(z-w)}{|z-w|^2}-w
 \qquad (z\in\Sph^{N-1}).
\]
This is the boundary map of the hyperbolic translation taking $v$ to $o$. Put $F(v)=\int_M |d(A_v\circ U)|^2\dd x$, and let
\begin{equation}\label{eq:mean}
 H(g,v)=E^{-1}\int_M e(x)A_v(U(gx))\dd x
       =E^{-1}\int_M e(g^{-1}x)A_v(U(x))\dd x .
\end{equation}
The second expression shows that $H$ is well defined on $G/K$. The subgroup $K$ is closed, so $G/K$ is a closed smooth manifold.

Apply \eqref{eq:variance} to the coordinates of $A_v\circ U\circ g$ after subtracting their weighted means. The energy is unchanged by these subtractions. Before subtracting, the squared coordinates sum to one; their weighted means form the vector $H(g,v)$. Since $g$ preserves the Dirichlet energy, this gives
\begin{equation}\label{eq:bound}
 F(v)\geq E(1-|H(g,v)|^2).
\end{equation}
If $F(v)=E$ and $H(g,v)=0$, each component attains equality with weighted mean zero. Thus each component solves $-\Delta f=ef$.

There is an $R>0$ such that $H(g,v)\ne0$ for all $g$ when $d_{\HH}(o,v)\ge R$. Indeed, the measures obtained by pushing $E^{-1}e(g^{-1}x)\dd x$ forward by $U$ are bounded by a common multiple of $U_*\dd x$. This latter measure has no atoms. For $z\in\Sph^{N-1}$, choose a nonzero $\xi\perp z$. The function $\langle U,\xi\rangle$ is not identically zero, and it solves $-\Delta f=ef$. Its nodal set contains $U^{-1}(z)$ and has measure zero by strong unique continuation. Thus small spherical caps have uniformly small mass. On a ray towards $\zeta\in\Sph^{N-1}$, the formula for $A_v$ gives $A_v(z)\to-\zeta$ uniformly outside any fixed cap about $\zeta$. By rotation this convergence is uniform in $\zeta$. It follows that $\langle H(g,v),\zeta\rangle<0$ once $v$ is far enough out on the ray, uniformly in $g$ and $\zeta$.

\subsection{Second variation of the Dirichlet energy}
For $z\in\Sph^{N-1}$, let $B_z$ be the Busemann function normalized by $B_z(o)=0$ and decreasing towards $z$. The map $A_v$ multiplies lengths at $z$ by $\exp(-B_z(v))$, so
\[
 F(v)=\int_M e(x)\exp(-2B_{U(x)}(v))\dd x .
\]
We have $F(o)=E$, and $dF(o)=0$ since $\int_M eU\dd x=0$. The identities $|dB_z|=1$ and $\Hess B_z=h-dB_z\otimes dB_z$ give
\begin{equation}\label{eq:hessian}
 \Hess F(v)=2F(v)(3Q_v-h),
\end{equation}
where $Q_v$ is the average of $dB_{U(x)}\otimes dB_{U(x)}$ at $v$ for the probability measure proportional to $e(x)\exp(-2B_{U(x)}(v))\dd x$. Taking the trace gives $\Delta_h F=2(3-N)F$.

The form $Q_v$ has trace one and is positive definite. Indeed, if a vector is in its kernel, then $dB_{U(x)}$ annihilates it wherever $e(x)>0$, and hence everywhere, since $\{e>0\}$ is dense. If $e$ vanished on an open set, $U$ would be constant there and a nonzero component orthogonal to that value would contradict unique continuation. Moving $v$ to $o$ now puts $A_v(U(M))$ in a great subsphere, because the Busemann gradients at $o$ are the negatives of the corresponding boundary directions. The inverse conformal map puts $U(M)$ in a round subsphere, hence in an affine hyperplane. The hyperplane contains the origin since $\int_M eU\dd x=0$, contrary to the spanning assumption. When $N\ge4$, at most two eigenvalues of $Q_v$ can be at least $1/3$. Three would exhaust the trace and leave a zero eigenvalue. By \eqref{eq:hessian}, $\Hess F$ has at least $N-2$ negative eigenvalues at every point.

\subsection{First-order motion of the weight}
With no target change, the simultaneous mean-zero condition already distinguishes the original eigenspace from every other one in the orbit. We will also need its first-order version.
At $v=o$ the only zero of $H(\cdot,o)$ on $G/K$ is the identity coset $K$. In fact, at any such zero the map $U\circ g$ solves the eigenfunction equation both with weight $e$, by \eqref{eq:bound}, and with weight $e\circ g$, by invariance of the Laplacian. Since $|U\circ g|=1$, the weights agree, and $g\in K$.

The differential $D_gH(K,o)$ is injective on $T_K(G/K)$. Represent a tangent by the Killing field $X$ of a one-parameter subgroup of $G$. If it lies in the kernel of the differential, then $V=XU$ has weighted mean zero. Differentiating the eigenfunction equation along the group action gives
\[
 (-\Delta-e)V=(Xe)U.
\]
Since $U\cdot V=0$, testing against $V$ gives $\int_M(|dV|^2-e|V|^2)\dd x=0$. By \eqref{eq:variance} each component contributes a nonnegative term, so each attains equality. Thus the derivative $V$ lies in the original first eigenspace, and the differentiated equation gives $Xe=0$. The one-parameter subgroup preserves $e$, so the original tangent is zero in $G/K$.

\subsection{Counting simultaneous zeros of the means}
For $N\geq4$, an orbit of dimension at least two would give a map from a closed manifold to a Euclidean space of the same dimension, with precisely one regular zero. We give the two cases of this construction.
Write $d=\dim(G/K)$, so $d\le N$ by injectivity. If $d=N$, the map $H(\cdot,o)$ from the closed $N$-manifold $G/K$ to $\R^N$ has one regular zero. This is impossible: as a map to the one-point compactification of $\R^N$, it misses infinity and has degree zero modulo two. Its one regular zero gives degree one.

Suppose then that $2\le d<N$, and put $k=N-d$. Take a small $k$-disk $D$ through $o$, tangent there to a subspace on which $\Hess F(o)$ is negative definite. Thus $F<E$ on $D\setminus\{o\}$. Pick $c$ between $\max_{\partial D}F$ and $E$. Enlarge $R$ so that $D$ lies in the ball of radius $R$. Write $r=d_{\HH}(o,v)$, and choose a smooth convex nondecreasing function $\eta$ that is zero for $r\le R$ and equals $\exp(3r)$ for large $r$. Set $\Phi(v)=F(v)-\eta(r)$. The radial term is convex on $\HH^N$, so the Hessian of $\Phi$ has at least $k$ negative eigenvalues everywhere. Also $F\le E\exp(2r)$ and $|\partial_r F|\le 2F$, by $|dB_z|=1$. Hence $\Phi$ tends to $-\infty$ and decreases along the rays outside a large ball.

The map $\partial D\to\{\Phi<c\}$ extends over a second $k$-disk. To see this, perturb $\Phi$ slightly to a Morse function in a large ball, leaving it unchanged outside. The perturbation can be chosen small enough in $C^2$ that all critical indices are at least $k$. Write $\widetilde\Phi$ for the perturbed function. Choose $\epsilon>0$ with $2\epsilon<c-\max_{\partial D}\Phi$ and make the perturbation smaller than $\epsilon$ in the uniform norm. Take a regular level $c'$ with $\max_{\partial D}\Phi+\epsilon<c'<c-\epsilon$. Then $\partial D$ lies below $c'$, and the sublevel of $\widetilde\Phi$ at $c'$ is contained in $\{\Phi<c\}$. A sufficiently low sublevel is the exterior of a radial graph and has the homotopy type of $\Sph^{N-1}$. The band from that level to $c'$ is compact. By the Morse attachment theorem \cite{Milnor}, only cells of dimension at least $k$ are attached in this band. The boundary has dimension $k-1$, so relative cellular approximation deforms its map into the low sublevel. It is null-homotopic there since $k-1<N-1$ (for $k=1$, the two boundary points can be joined there).

Glue the two disks to obtain a continuous map $v:\Sph^k\to\HH^N$. Write $p_0$ for the center of the first disk, where $v(p_0)=o$. On the second disk either $r>R$ or $F=\Phi<c<E$, and in both cases $H(g,v)$ cannot vanish. On the first disk, \eqref{eq:bound} rules out zeros except over $o$. Thus the map $(g,p)\mapsto H(g,v(p))$ on $(G/K)\times\Sph^k$ has just one zero, at $(K,p_0)$. It is smooth near that zero.

The zero is regular. Along a smooth curve tangent to the kernel of the differential, $H=O(t^2)$. By \eqref{eq:bound}, $F\ge E-O(t^4)$. Since $o$ is critical and the Hessian is negative definite on $T_oD$, the disk component of the tangent vanishes. The injectivity of $D_gH(K,o)$ then gives zero for the group component as well. The domain has dimension $d+k=N$, so the differential is invertible. The degree contradiction applies again, proving $d\leq1$ for $N\geq4$.

\subsection{The three-function case}\label{sec:two-sphere-proof}
The mod-two degree argument for $H(\cdot,o)$ rules out $d=N$ without using the Hessian estimate. Thus $d\leq2$ for $N=3$, and $d\leq1$ for $N=2$.

Suppose that $N=3$ and $d=2$. In this case equality in the spectral comparison puts a restriction on the functions themselves.

For each $gK$, let $\mu_g$ be the probability measure on $\Sph^2$ obtained by pushing $E^{-1}e(g^{-1}x)\dd x$ forward by $U$. The function
\[
 v\longmapsto \int_{\Sph^2}B_z(v)\dd\mu_g(z)
\]
has positive definite Hessian: equality in the Busemann Hessian formula in any nonzero direction would concentrate $\mu_g$ on two points. It is proper. Indeed, outside a fixed small cap about the endpoint of a ray, $B_z(v)\geq r-C$, where $r=d_{\HH}(o,v)$; on the cap $B_z(v)\geq-r$, and the cap can be chosen to have mass less than $1/4$, uniformly in $g$ and the endpoint. There is therefore a unique minimum $b(gK)$. Transporting the gradient to $o$ by the hyperbolic isometry inducing $A_v$ gives $-H(g,v)$, so $H(g,b(gK))=0$. The positive definite Hessian and the implicit function theorem make $b$ smooth and $D_vH$ invertible at its zeros. Since $H(\cdot,o)$ vanishes only at $K$ and $D_gH(K,o)$ is injective, we have $b^{-1}(o)=\{K\}$ and $Db(K)$ is injective.

In $\HH^3$ the trace of \eqref{eq:hessian} shows that $F$ is harmonic. By \eqref{eq:bound}, $F\geq E$ on the image of $b$. This image is a single embedded disk near $o$, by injectivity of $Db(K)$, uniqueness of the preimage, and compactness of $G/K$. For a point outside the image, project the image radially onto a sphere about the point and take the degree modulo two of the resulting map from $G/K$. The degree is constant on each component of the complement and is zero outside a large ball. It changes by one across the disk near $o$: along a short transversal segment $\gamma$, the map $(gK,t)\mapsto b(gK)-\gamma(t)$ in ball coordinates has exactly one regular zero. The degree on the boundary of $(G/K)\times[0,1]$ is therefore one modulo two, so the degrees at the two endpoints differ. Thus a bounded component of the complement lies on one side of the disk at $o$. Its boundary lies in the image of $b$. If $F$ were nonconstant, the minimum principle would give $F>E$ inside that component, and the Hopf boundary lemma at $o$ would give $dF(o)\ne0$. This contradicts $dF(o)=0$. We conclude that $F\equiv E$.

For $g\notin K$, equality in \eqref{eq:bound} now implies that $A_{b(gK)}\circ U\circ g$ is harmonic, hence so is $A_{b(gK)}\circ U$. Write $A_{b(gK)}^*g_{\rm rd}=e^{2u}g_{\rm rd}$, where $g_{\rm rd}$ is the round metric, and set $S=dU\,dU^*$, viewed as an endomorphism of the target tangent plane along $U$. Taking the trace of the change of the target Levi-Civita connection under this conformal change gives
\begin{equation}\label{eq:target-conformal-change}
 (2S-\operatorname{tr}(S)I)\nabla u=0
\end{equation}
at $U(x)$. The conformal factor of $A_{b(gK)}$ has exactly two critical points. Away from their preimages the traceless symmetric operator in this equation has a nonzero vector in its kernel, so it vanishes. The complement of the preimages is dense by unique continuation. Thus $U$ is horizontally weakly conformal everywhere and, being harmonic, is a harmonic morphism \cite{Fuglede}.

Finally, let $\beta$ be any smooth nonnegative weight of positive mass. Apply Hersch's lemma to the pushforward of $\beta\dd x/\int_M\beta\dd x$ under $U$ to choose $A_v$ so that $A_v\circ U$ has weighted mean zero. Testing the first weighted eigenvalue with the three centered coordinates gives $\lambda_1(g,\beta)\int_M\beta\dd x\leq F(v)=E$. The density $e$ attains equality by definition. This proves the last part of Theorem~\ref{thm:main}.

\section{The first eigenspace in the two-dimensional orbit}\label{sec:maximizing-ball}

\begin{theorem}\label{thm:maximizing-ball}
Suppose the orbit in Theorem~\ref{thm:main} has dimension two, and assume $G$ is connected. After a conformal change of coordinates on the target, the three first eigenfunctions define a harmonic submersion $V:M\to\Sph^2$ equivariant for a surjection $G\to SO(3)$. The orbit is a two-sphere. In particular, if $M$ is a surface, it is diffeomorphic to $\Sph^2$.

Let $\epsilon=|dV|^2$, and write $J_b$ for the round area Jacobian of $A_b$, with $b$ in the open unit ball of $\R^3$ in hyperbolic ball coordinates. Among weights of mass $E$, the maximizing weights are exactly
\[
 \beta_b=\epsilon J_b(V),\qquad |b|\le r_*,
\]
for some $0<r_*<1$ if $\dim M>2$. For $|b|<r_*$ the first eigenspace consists of the three coordinate functions of $A_b\circ V$. At $|b|=r_*$ its dimension increases. There are constants $c,C>0$ such that for every unit $p$ and all $r>r_*$ sufficiently close to $r_*$,
\[
 c(r-r_*)\le 1-\lambda_1(g,\beta_{rp})\le C(r-r_*).
\] If $\dim M=2$, all $|b|<1$ give maximizing weights, with first eigenspace of dimension three.
\end{theorem}

\begin{proof}
We first show that the action on $M$ induces an action on the sphere. The original map $U$ is onto: if its image missed a point, the two stereographic coordinates from that point would pull back to harmonic functions on the closed manifold $M$, so $U$ would be constant.

For $g\in G$ put $W_g=A_{b(gK)}\circ U\circ g$. By the equality case of \eqref{eq:bound}, its three components lie in the same first eigenspace as those of $U$. The six components of $2^{-1/2}(U,W_g)$ have squares summing to one. Since the orbit of the eigenspace has dimension two, Theorem~\ref{thm:main} says that the six components span at most three dimensions. The components of $U$ are independent, so $W_g=R_g U$ for some real $3\times3$ matrix $R_g$. Since $U$ is onto and $|W_g|=1$, $R_g$ is orthogonal.

Thus $U(gx)=T_g(U(x))$, where $T_g=A_{b(gK)}^{-1}\circ R_g$ is conformal. Surjectivity gives $T_{gh}=T_g\circ T_h$. The barycenter $b(gK)$ is smooth, and the values of $W_g$ at three points whose images under $U$ form a basis determine $R_g$ smoothly in $g$. This gives a smooth action on the sphere.

The hyperbolic extensions of this compact group of conformal transformations have a fixed point, obtained by minimizing the average squared distance from a compact orbit. Changing target coordinates by a conformal map gives $V$ equivariant for round isometries. Then $\epsilon$ is $G$-invariant and the original $e$ is $\beta_{b_0}$ for some $b_0\ne0$. A connected proper subgroup of $SO(3)$ has dimension at most one, so it could not give the assumed orbit dimension. Hence the action on the target is onto $SO(3)$. The critical values of $V$ are rotation-invariant, and Sard's theorem implies there are none. Also, the stabilizer of $\beta_{b_0}$ is the preimage of the rotations fixing the unique pole where $J_{b_0}$ is largest. This identifies the orbit with $\Sph^2$. In dimension two the submersion is a covering, hence a diffeomorphism.

We next split the eigenvalue problem into the functions pulled back from $\Sph^2$ and their orthogonal complement $\mathcal W$ in $L^2(\epsilon\,\dd x)$. Here $\epsilon>0$ and $V_*(\epsilon\,\dd x)$ is $E$ times normalized round area. The Laplacian of $f\circ V$ is $(\epsilon/2)(\Delta_{\Sph^2}f)\circ V$. Integration by parts against pulled-back spherical harmonics therefore gives orthogonality for the Dirichlet form. The splitting holds on $H^1$: the finite orthogonal projections onto pulled-back harmonics have energy bounded by that of the original function, and converge in $L^2$. The splitting holds for the weighted $L^2$ form of every $\beta_b$, since the extra factor $J_b(V)$ is pulled back. On the pullback subspace the weighted problem is the ordinary problem on the round metric $J_b g_{\rm rd}$, with eigenvalues divided by two. Thus the first positive eigenvalue on this subspace is one, with multiplicity three, for every $b$.

There are no other candidates for equality. If a smooth nonnegative $\beta$ of mass $E$ attains the bound of Theorem~\ref{thm:main}, center $V$ against $\beta$ by $A_b$. The sum of the Dirichlet energies of the centered coordinates is $E$, since $V_*(\epsilon\,\dd x)$ is uniform. The coordinates have square sum one and $\beta$-mean zero. Equality in the first-eigenvalue inequality makes each a first eigenfunction for $\beta$. Applying the Laplacian to their square sum gives $\beta=\beta_b$.

If $\dim M=2$, every function is pulled back from the sphere because $V$ is a diffeomorphism. The entire open ball gives maximizing weights, all with first eigenspace of dimension three. This finishes the surface case.

Assume now that $\dim M>2$. The complementary space is nonzero because there are smooth functions that vary along a fiber. Set
\[
 S(b)=\sup_{0\ne f\in\mathcal W\cap H^1}
       \frac{\int_M\beta_b f^2\dd x}{\int_M|df|^2\dd x}.
\]
The function $S$ is continuous and the supremum is attained, by the Poincar\'e inequality and Rellich compactness on the subspace of weighted mean zero. The first positive eigenvalue of $\beta_b$ is $\min\{1,1/S(b)\}$. Rotations show that $S$ depends only on $|b|$. For each fixed $f$ the quotient is harmonic in the hyperbolic ball, since $J_b$ is its Poisson kernel \cite[Theorem~5]{Symeonidis}. The maximum principle shows that $S$ is nondecreasing in $|b|$. If it were equal at two radii, a maximizing function at the smaller radius would maximize at every parameter inside the larger ball, by the strong maximum principle. Since the two subspaces are orthogonal for both the Dirichlet form and the weighted $L^2$ inner product, the Euler equation on $\mathcal W$ extends to all test functions. At two such parameters, one of them zero, this would give
\[
 -\Delta f=S^{-1}\epsilon f=S^{-1}\epsilon J_b(V)f.
\]
For $b\ne0$, the level set $J_b(V)=1$ has empty interior, since $V$ is a submersion. This is impossible for a nonzero continuous $f$. Thus $S$ is strictly increasing, and $S(0)<1$ since the original $b_0\ne0$ attains equality.

Theorem~\ref{prop:fiber-concentration} below gives $S(rp)\to\infty$ at every pole $p$, since the pullback spectrum stays fixed. This gives the unique radius $S(r_*)=1$ and the asserted dimensions.

To see the linear decrease, fix a pole $p$ and an energy-normalized maximizing $f$ for $S(r_*p)$. Its mass for $\beta_b$ is harmonic in $b$, strictly less than one inside the $r_*$-ball, and one at $r_*p$. The Hopf boundary lemma gives a strictly positive outward derivative there. Thus $S(rp)\ge1+c(r-r_*)$ just outside the boundary. The reverse estimate $S(rp)\le1+C(r-r_*)$ follows from the uniform $L^\infty$ bound on the radial derivative of the weight near this fixed radius and Poincar\'e's inequality. Taking the reciprocal gives the linear decrease, uniformly in the pole by rotation.
\end{proof}

\begin{corollary}\label{cor:nodal-fibers}
In Theorem~\ref{thm:maximizing-ball}, the common zero set of two independent functions from the spherical three-dimensional subspace consists of two connected fibers of $V$. The two nodal hypersurfaces meet transversely there. The connected components of the common zero sets of such pairs recover the fibers. A single first eigenspace determines the fiber partition, including at the boundary of the maximizing ball.

In dimension three, $M$ is diffeomorphic to $\Sph^2\times\Sph^1$ or to a lens space $L(p,1)$, up to orientation. Every nonzero function in the spherical subspace has a torus as its nodal set, and the closures of the two nodal domains are solid tori. On $\Sph^3$ the two curves in a common zero set form a Hopf link.
\end{corollary}

\begin{proof}
Write $W=A_b\circ V$. The common zero set downstairs of two independent linear functions on $\Sph^2$ is a pair of antipodal points, and their differentials there are independent. The pullback is transverse since $W$ is a submersion. Its fibers are connected: a proper submersion is a fiber bundle, and the monodromy of the components of a fiber is trivial since $\Sph^2$ is simply connected. Connectedness of $M$ then leaves only one component. Each point downstairs belongs to such a common zero set, which proves recovery.

In dimension three, the fibers are circles. They can be oriented consistently over the simply connected base, and normalized arclength in each fiber reduces the transition maps to rotations. The circle bundle is classified by the winding of its transition map along an equator. Winding zero gives the product, and winding of absolute value $p>0$ gives the quotient of the Hopf bundle by the group of order $p$ in the fiber circle, namely $L(p,1)$ \cite[Section~3.1]{AlbersGeigesZehmisch}. The two closed hemispheres determined by a linear function pull back to trivial circle bundles over disks. Their common boundary gives the nodal torus. When $M=\Sph^3$, any two distinct fibers of the Hopf bundle form a Hopf link \cite[Section~2.2]{AlbersGeigesZehmisch}.

At a boundary parameter $\beta_b$, the weight has a two-dimensional orbit. Pair the three coordinates of $A_b\circ V$ with any other family of first eigenfunctions whose squares sum to one, dividing the resulting family by $\sqrt{2}$. Theorem~\ref{thm:main} bounds the dimension of its span by three. Thus the spherical three-plane is exactly the span of all entries of such families, and is determined by the full first eigenspace. The fiber through $x$ is the connected component through $x$ of the common zeros of the functions in this plane that vanish at $x$.
\end{proof}

\subsection{The low eigenvalues when the weight concentrates}
As the weight concentrates on one fiber, the spectrum on pullbacks in Theorem~\ref{thm:maximizing-ball} stays fixed. Yet every fixed positive eigenvalue of the full problem tends to zero with the same leading term.

\begin{theorem}\label{prop:fiber-concentration}
Let $V:M\to\Sph^2$ be a horizontally conformal submersion from a closed connected manifold of dimension greater than two. Write $\epsilon=|dV|^2$ and $\beta_r=\epsilon J_{rp}(V)$, where $p\in\Sph^2$ is fixed. If $\lambda_k(\beta_r)$ are the positive weighted eigenvalues in increasing order with multiplicity, then, for each fixed $k\ge1$,
\[
  \lim_{r\uparrow1}\log\frac{1}{1-r}\,\lambda_k(\beta_r)=\frac14 .
\]
\end{theorem}

\begin{proof}
Set $h=1-r$, $L=\log(1/h)$, and write $s$ for colatitude about $p$. Over a small cap $s<R$, use the horizontal lifts of radial geodesics to identify the fibers with $F=V^{-1}(p)$. The fiber volume is $(1+O(s))\,dV_F$ in these coordinates. If $\kappa$ is the dilation, then $\epsilon=2\kappa^2$. Coarea cancels $\kappa^2$: the mass measure is $2J_{rp}(s)\sin s\,ds\,d\theta\,dV_{V^{-1}(s,\theta)}$, and the energy bounds the integral of $|\partial_s u|^2\sin s$ against the same angular and fiber volumes, without the factor $2J_{rp}$.

For the upper bound take a smooth function $f$ on $F$, extend it constantly along the horizontal radial lifts, and multiply it by $\chi_h(s)$, equal to $1$ up to $h$, $\log(R/s)/\log(R/h)$ from $h$ to $R$, and $0$ beyond $R$. The radial derivative gives energy $(2\pi/L)\|f\|_{L^2(F)}^2+o(L^{-1})$. The derivatives of $f$ cost $O(L^{-2})$ since $\int_0^R\chi_h^2\sin s\,ds=O(L^{-2})$, and the cross term vanishes by radial constancy. The weighted squared norm tends to $8\pi\|f\|_{L^2(F)}^2$: the Jacobian has spherical mass $4\pi$, concentrates on the scale $s\asymp h$, and at that scale $\chi_h$ tends to $1$. These estimates are uniform on any fixed finite-dimensional space of smooth $f$. Since $\dim F>0$, choose such a space of dimension $k+1$ and apply min--max, counting the constant eigenfunction at index zero.

For the lower bound subtract the unweighted volume mean of $u$ and write $D=\int_M|du|^2$. By Poincar\'e and averaging in $s$ there is $s_0\in[R/2,R]$ such that the integral of $|u(s_0,\theta,z)|^2$ in $\theta$ and $z\in F$ is at most $C_R D$. On each radial line, for $s<R/2$, Cauchy--Schwarz gives
\[
 |u(s)-u(s_0)|^2\le
 \left(\int_0^{s_0}|\partial_t u|^2\sin t\,dt\right)
 \left(\log(s_0/s)+O(R^2)\right).
\]
Now $\int_0^{R/2}2J_{rp}(s)\sin s\log(s_0/s)\,ds=4L+O_R(1)$, uniformly for these $s_0$. Indeed, with $x=2r(1-\cos s)/h^2$ the radial Jacobian measure is $(1+r)^2(2r)^{-1}(1+x)^{-2}\,dx$, of total mass $2$ before truncation, and the logarithm of $s/h$ has bounded absolute integral. Use $|a+b|^2\le(1+\eta)|a|^2+(1+\eta^{-1})|b|^2$ with $\eta=L^{-1/2}$. The $u(s_0)$ term is $O_R(\sqrt L)D$, and the radial term is at most $(1+O(R))(4L+o(L))D$, using the fiber volume comparison in both integrals. Outside $s<R/2$ the weight is $O_R(h^2)$. Weighted variance is no greater than the squared norm computed with the unweighted mean subtracted. Letting first $h\to0$ and then $R\to0$ proves the lower bound for $\lambda_1$, hence for every fixed $k$.
\end{proof}

\section{The ordinary first eigenspace on a homogeneous manifold}
Here the ordinary first eigenfunctions furnish the test functions. The key point is whether centering them against a new weight can raise their total Dirichlet energy. We first record a consequence of the exceptional case of Theorem~\ref{thm:main} for later use on round spheres and flat tori.

\begin{lemma}\label{lem:fibers}
Let a compact connected group $G$ act transitively by isometries on $M$. Regard a first eigenmap as a map to the smallest great sphere containing its image. If the orbit of its density has dimension two, that sphere is a two-sphere. A conformal transformation of it makes the eigenmap $G$-equivariant for a transitive action by round isometries. After scaling the target it is a Riemannian submersion. Before this scaling, the coordinates of the resulting map to the unit sphere are ordinary first eigenfunctions on $M$.
\end{lemma}

\begin{proof}
Apply Theorem~\ref{thm:maximizing-ball}. By transitivity on $M$, $\epsilon=|dV|^2$ is constant, equal to $E/\operatorname{Vol}(M,g)$. Thus the dilation is constant and a rescaling of the round metric makes $V$ a Riemannian submersion. The weight $\epsilon$ has first weighted eigenvalue one. Since $\epsilon$ is constant, the coordinates of $V$ belong to the ordinary first eigenspace.
\end{proof}

\begin{proof}[Proof of Theorem~\ref{thm:homogeneous}]
Write $L=\lambda_1(g)$, let $\mathcal E$ be the ordinary first eigenspace, and set $W=\mathcal E\ominus\mathcal E^{G'}$, the orthogonal complement of the functions fixed by $G'$. Normality of $G'$ makes $W$ invariant under $G$. For an orthonormal real basis $u_1,\ldots,u_N$ of $W$, the sum $C=\sum_i u_i^2$ is a positive constant by transitivity. The map $V=C^{-1/2}(u_1,\ldots,u_N)$ takes values in the unit sphere, spans $\R^N$, and is equivariant for the orthogonal action on its values. Since $-\Delta V=LV$ and $|V|=1$, we have $|dV|^2=L$. The image of $V$ is one $G$-orbit and $V$ is a submersion onto that orbit, as is seen by differentiating the action.

Every nonzero vector in the target representation has an orbit of dimension at least two. An orbit of dimension zero would give a vector fixed by $G'$. An orbit of dimension one is a circle, on which $G$ acts by rotations for the induced metric. Here again $G'$ would fix the vector. Both contradict the definition of $W$. In particular $N\geq3$.

For any admissible $\beta$, apply Hersch's lemma to center $A_v\circ V$ against $\beta$. The pushforward measure has no atoms because $V$ is a submersion onto a positive-dimensional orbit. Applying the weighted Rayleigh inequality to the centered coordinates and summing gives
\begin{equation}\label{eq:homogeneous-rayleigh}
 \lambda_1(g,\beta)\int_M\beta\dd x\leq F_V(v).
\end{equation}
It remains to compare this energy with $L\operatorname{Vol}(M,g)$.

Suppose first that $N\geq4$. Let $F_V$ be the energy of $A_v\circ V$, with $A_v$ as in Section~\ref{sec:orbit-proof}. By equivariance, $F_V$ is invariant under the orthogonal action of $G$ on the ball. Formula \eqref{eq:hessian} gives at least $N-2$ negative Hessian directions at every point. At $o$ the Hessian is negative definite: orthonormality and $C=N/\operatorname{Vol}(M,g)$ give $Q_o=h/N$.

Fix any $w\ne o$. As in the proof of Theorem~\ref{thm:main}, subtract a smooth convex radial function that vanishes on a ball containing $o$ and $w$ and equals $\exp(3r)$ for large hyperbolic distance $r$. The resulting function $\Phi$ is $G$-invariant, tends uniformly to $-\infty$, and has at least $N-2$ negative Hessian directions everywhere. At a critical point other than $o$, the orbit is tangent to the kernel of the Hessian and has dimension at least two. It follows that the orbit has dimension exactly two and that the Hessian is negative definite on its normal space. Each critical orbit is thus isolated among critical orbits and is a strict maximum in all normal directions.

To see that there is only one such orbit, follow the positive gradient of $\Phi$. Each trajectory stays in a compact superlevel set. Its accumulation set is connected and lies in the critical set: the integral of the squared gradient is finite along the trajectory, and on this compact set the gradient is uniformly continuous along the flow. Only finitely many critical orbits meet a compact superlevel set, since each is isolated. The trajectory must therefore approach one critical orbit. The set of initial points whose trajectory approaches that orbit is open. Indeed, choose a small tube in which the orbit is the only critical set, with boundary values strictly below the value on the orbit. A trajectory entering the tube above those boundary values stays inside, as do the trajectories from nearby initial points. These disjoint open sets cover hyperbolic space, which is connected. Hence $o$ is the only critical orbit. The function $\Phi$ attains its maximum there. The penalty vanishes at $o$ and at the chosen $w$, so $F_V(w)<F_V(o)=L\operatorname{Vol}(M,g)$.

This proves the upper bound when $N\geq4$. The constant weight attains $L\operatorname{Vol}(M,g)$, and equality forces $v=o$. The coordinate equations then give $LV=\lambda_1(g,\beta)\beta V$, so the weight is constant.

If $N=3$, the action on the target is through $SO(3)$, and its image is all of $SO(3)$: a proper connected subgroup is abelian and the action is nontrivial on $G'$. The same holds for the image of $G'$. By equivariance, $V$ sends normalized volume to normalized area on $\Sph^2$. As $|dV|^2=L$, the area formula on the target gives $F_V(v)=L\operatorname{Vol}(M,g)$ for all $v$. This proves the bound by \eqref{eq:homogeneous-rayleigh}. Normalize a maximizing weight to have mean one. Equality in the coordinate Rayleigh inequalities makes $A_v\circ V$ a harmonic map and gives
\[
 \beta=J_{A_v}\circ V .
\]
Indeed, its weighted eigenvalue is $L$, and its energy density is both $L\beta$ and $LJ_{A_v}\circ V$. Averaging $\beta$ over $G'$ thus gives the constant one. If $\mathcal E^{G'}\ne0$, every $G'$-invariant first eigenfunction has the same mean and squared norm for the weight $\beta$ as for the constant weight. It attains the weighted Rayleigh bound, so its ordinary and weighted equations give $(\beta-1)u=0$. The sum of squares of an orthonormal basis of $\mathcal E^{G'}$ is a positive constant by $G$-invariance and transitivity. Hence $\beta=1$.

Finally, for a nonconstant maximizing weight the centering parameter is not zero. The maps $V$ and $A_v\circ V$ are both harmonic. By \eqref{eq:target-conformal-change} and $\operatorname{tr}(dV\,dV^*)=L$, we have $2dV\,dV^*=LI$ off the preimages of the two critical points of the conformal factor of $A_v$. It holds everywhere by continuity and the submersion property. Thus $V$ is a Riemannian submersion after changing the target radius to $\sqrt{2/L}$. This constant scaling leaves the M\"obius area Jacobian unchanged.
\end{proof}

The Berger spheres in Appendix~\ref{sec:berger-weights} give nonconstant maximizing weights. They suggest looking for the same phenomenon on other manifolds that fiber over the two-sphere.

\section{Round spheres, flat tori, and sharpness}

\begin{corollary}
Let $G$ be connected, and let $U$ satisfy the hypotheses of Theorem~\ref{thm:main} with $N\ne3$. The commutator subgroup of $G$ preserves $e$. In particular, if a compact connected semisimple group acts transitively on $M$ by isometries, then $e$ is constant. In that case the components of $U$ are ordinary first eigenfunctions of $M$.
\end{corollary}

\begin{proof}
If $G/K$ has dimension zero, then $G=K$. Otherwise $G/K$ is a circle. Equip it with a $G$-invariant Riemannian metric. Since $G$ is connected, it acts on this circle by rotations, so the commutator subgroup acts trivially. In particular it fixes the identity coset and is contained in $K$. If $G$ is semisimple, the action by rotations is trivial. Transitivity on $M$ then gives constant $e$; the last claim follows from \eqref{eq:variance} and the eigenfunction equation.
\end{proof}

On the unit round $\Sph^n$, $n\geq3$, take $G=SO(n+1)$. A one-dimensional orbit would be a circle on which $SO(n+1)$ acts by rotations. The action is trivial because $SO(n+1)$ is connected and semisimple. If the orbit has dimension two, Lemma~\ref{lem:fibers} gives a map to the unit two-sphere whose three coordinates are ordinary first eigenfunctions. These would be linear functions on $\R^{n+1}$, and three linear functions cannot have sum of squares one on the unit sphere when $n+1>3$. Thus the density is constant. The components of $U$ are ordinary first eigenfunctions, so $U(x)=Ax$ for a linear map $A:\R^{n+1}\to\R^N$. The identity $|Ax|=1$ for all unit $x$ gives $A^{\mathsf T}A=I$. Since the image of $U$ spans $\R^N$, $A$ is onto. Thus $N=n+1$ and $U$ is the standard inclusion up to an orthogonal transformation.

\begin{corollary}
On a flat torus $\R^m/\Gamma$, the energy density of a first eigenmap as in Theorem~\ref{thm:main} is constant or has the form $e(x)=f(\ell(x)\bmod\mathbb Z)$, where $\ell:\R^m\to\R$ is a nonzero linear functional with $\ell(\Gamma)\subset\mathbb Z$ and $f$ is smooth on $\R/\mathbb Z$.
\end{corollary}

\begin{proof}
Apply the theorem to the group of translations. If its orbit had dimension two, Lemma~\ref{lem:fibers} would give a transitive action of a compact connected abelian group by round isometries of $\Sph^2$, which is impossible. If $e$ is not constant, its stabilizer has codimension one, and the quotient by the full stabilizer is a circle group. The quotient homomorphism has the stated form, and $e$ descends to the quotient.
\end{proof}

If the density is nonconstant, the translations in the identity component of its stabilizer act nontrivially on the weighted first eigenspace. Otherwise every component of $U$ would descend to the one-dimensional flat quotient. There it would define a harmonic curve in the sphere, hence a geodesic of constant speed. This would make $e$ constant. A nontrivial real representation of a connected torus contains a two-dimensional rotation plane. Thus the symmetry accounts for a pair of first eigenfunctions in this case.

\subsection{Sharpness}
The two-sphere exception in Theorem~\ref{thm:main} occurs. On the unit round $\Sph^2$, take a nontrivial stereographic dilation $U$. The pullback of the round metric is $U^*g_{\rm rd}=(e/2)g_{\rm rd}$. By conformal invariance of the Dirichlet integral in dimension two and the first eigenvalue $2$ of the round sphere, $U$ satisfies \eqref{eq:variance}. It is harmonic, so it is a first eigenmap. The density has a unique maximum at one pole and is invariant under rotations about the polar axis. Its stabilizer in $SO(3)$ is exactly that circle of rotations. The orbit therefore has dimension two.

The bound one is also attained. On a rectangular flat two-torus of aspect ratio $b>1$, Morozov's map $u_{0,b}^{1,1,0}$ into $\Sph^3$ has nonconstant energy density and spectral index one \cite[Theorems~1 and~5]{Morozov}. In the notation here, spectral index one means that $1$ is the first positive eigenvalue for the weight $e$. The map spans $\R^4$: one complex coordinate rotates with the horizontal variable, and the other has nonconstant phase and is nowhere zero. The density is independent of the horizontal variable, but is not invariant under all translations. Its orbit under translations has dimension one. The real and imaginary parts of the horizontal complex coordinate have no common zero, and their phase winds around the horizontal circle.

The same sharpness example gives nonconstant densities in every higher domain dimension. More generally, let $U$ be any first eigenmap on $M$ with density $e$, and let $Y$ be a closed connected Riemannian manifold with $\lambda_1(Y)>\max_M e$. On the product $M\times Y$, define $\widetilde U(x,y)=U(x)$. The eigenfunction equation is unchanged. To check \eqref{eq:variance}, let $f$ have weighted mean zero and write $f=\bar f+f_0$, where $\bar f(x)$ is the average over $Y$. The integrals of $ef^2$ and $|df|^2$ split into the terms for $\bar f$ and $f_0$. The inequality on $M$ controls the first term, and the Poincar\'e inequality on $Y$ controls the second, since $f_0(x,\cdot)$ has mean zero and $e(x)<\lambda_1(Y)$. Thus $\widetilde U$ is a first eigenmap. Taking $Y$ to be a sufficiently small round sphere of any positive dimension gives the examples, with the same one-dimensional orbit under torus translations.

\section{First eigenfunctions and maximizing metrics on two-tori}
The flat metric fixes the Dirichlet form, and the conformal factor enters only as a weight in the eigenfunction equation. We first show that two or three first eigenfunctions cannot have square sum one for a nonconstant weight on a flat torus. For a maximizing weight in a non-rhombic class this rules out the exceptional orbit. The circle of translations then splits the first eigenspace into Fourier modes, and the nodal domains of the zero mode determine its winding.

For a pair of eigenfunctions without a common zero, winding gives a topological obstruction \cite{Donnelly,Gichev}. At the first positive eigenvalue there is a further restriction: the two-domain bound forces the winding class to be primitive.

\begin{lemma}\label{lem:primitive-phase}
Two real first eigenfunctions with no common zero define a phase with primitive winding class. On a Riemannian two-torus the phase is a submersion to the circle, with connected fibers.
\end{lemma}
\begin{proof}
Write $u+iv=Ae^{i\theta}$ with $A>0$. The eigenfunction equations give $\operatorname{div}(A^2\nabla\theta)=0$, since $A^2d\theta=u\,dv-v\,du$. If the winding class vanished, a global real lift of $\theta$ could be used as a test function, giving $d\theta=0$. A constant phase would make a real combination of the first eigenfunctions everywhere positive, which is impossible. If the class were divisible by an integer $k>1$, the phase would lift through the degree-$k$ cover of the circle. The lift would be onto, since its class is nonzero. The two sign semicircles for $u$ lift to $2k$ disjoint arcs, all with nonempty preimage. Thus $u$ would have at least $2k$ nodal domains, contrary to the first-eigenvalue case of Courant's theorem.

At a critical point of the phase on a surface, rotate the pair so that there is a local expression $v=A\sin(\theta-\theta(x_0))$. Its leading Taylor term is a harmonic polynomial of degree $m\ge2$, by unique continuation and the eigenfunction equation. The phase gradient then has an isolated zero of index $1-m$. On the torus these negative indices cannot sum to zero, so there are no critical points. The phase is therefore a fibration. If a fiber had $q$ components, the monodromy would permute them transitively and the image of the fundamental group in that of the circle would be $q\Z$. Primitiveness gives $q=1$.
\end{proof}

\begin{lemma}\label{lem:smallrank}
On a flat two-torus, if there is a family of at most three first eigenfunctions whose squares sum to one, then the weight is constant.
\end{lemma}
\begin{proof}
A harmonic map into a circle has a locally defined harmonic phase. Its differential is a harmonic one-form on the torus. Such a form is parallel for the flat metric, so the energy density is constant. It remains to consider a map that spans $\R^3$.

The Hopf differential is constant in flat coordinates. If it vanishes, $U$ is holomorphic or antiholomorphic. Montiel and Ros exclude index one for such a map from a torus to the two-sphere \cite[Corollary~8(b)]{MontielRos}; here is a proof using the same centering argument as above. Its energy density vanishes precisely on the branch set $Z$, which is finite and nonempty by Riemann--Hurwitz. Let $T$ denote the torus acting on itself by translations and fix $s\in T$. The pushforward by $U$ of $e(x-s)\dd x$ has no atoms, so Hersch's centering lemma \cite{Hersch} gives $v$ with $H(s,v)=0$, where $H$ is as in \eqref{eq:mean}. The map $f=A_v\circ U(\cdot+s)$ is again holomorphic or antiholomorphic and has the same degree as $U$. Its energy is therefore $F(v)=E$. By the equality case in \eqref{eq:bound}, each coordinate of $f$ satisfies $-\Delta f_i=ef_i$. Taking the Laplacian of $\sum_i f_i^2=1$ gives $|df|^2=-\sum_i f_i\Delta f_i=e$. Its branch set is $Z-s$. This gives $Z-s=Z$ for every $s\in T$, which is impossible.

If the Hopf differential is nonzero, use Euclidean coordinates $x,y$ on the cover in its principal directions, with $|U_x|^2-|U_y|^2=\kappa^2>0$ and $U_x\cdot U_y=0$. Let $e_1=U_x/|U_x|$, $e_2=U\times e_1$, and write $U_x=\kappa\cosh w\,e_1$, $U_y=\kappa\sinh w\,e_2$, where $w$ is signed and smooth. Compatibility of the two derivatives and harmonicity give the connection form $\omega=-w_y\,dx+w_x\,dy$, with the convention $D e_1=\omega e_2$. Its curvature on the unit sphere gives
\[
 -\Delta w=f(w),\qquad f(w)=\kappa^2\sinh w\cosh w,\qquad
 e=f'(w).
\]
Ritor\'e and Ros use the same sinh--Gordon equation and potential in their study of constant-mean-curvature tori \cite[proof of Theorem~3]{RitoreRos}. Here, if $w\not\equiv0$, integration gives $\int_T f(w)\dd x=0$, so $w$ takes both signs. Test the equation on the positive and negative parts of $w$. The quadratic form $\int(|d\phi|^2-e\phi^2)$ is negative on each of them, since $tf(t)<t^2f'(t)$ for $t\ne0$. The cross term vanishes because the two parts and their gradients have disjoint supports up to null sets. Their span is a two-dimensional subspace on which the form is negative definite. This contradicts \eqref{eq:variance}, which makes the form nonnegative on the codimension-one subspace of functions with weighted mean zero. Hence $w=0$. The map depends on one flat coordinate and follows a great circle with constant energy density.
\end{proof}

We now fix $a^2+b^2>1$. The existence theorem of Petrides \cite{Pet}, or the min-max construction in \cite[Theorem~1.3]{KSsurfaces}, gives a first eigenmap on $(\T_{a,b},g_{a,b})$ with $E=\Lambda_1([g_{a,b}])$. Its density may initially vanish. Conversely, every maximizing metric, after scaling its first eigenvalue to one, has this form; see \cite[Theorems~1.1 and~1.4]{KSsurfaces}.

To determine the translation symmetry we compare the Rayleigh quotient with that of the first two flat eigenfunctions. The dual lattice of $\T_{a,b}$ consists of the vectors $(j,(l-aj)/b)$, $j,l\in\Z$. Its shortest nonzero vectors are precisely $\pm(0,b^{-1})$: for $|j|=1$ use $a^2+b^2>1$, and for $|j|\geq2$ use $b^2\geq3/4$. Thus $\lambda_1(g_{a,b})=4\pi^2/b^2$. By \cite[Theorem~1.1]{Kar}, see also \cite[Theorem~1]{Morozov},
\begin{equation}\label{eq:strict}
 E=\Lambda_1([g_{a,b}])>4\pi^2/b
\end{equation}
for an eigenmap attaining the supremum. By Lemma~\ref{lem:smallrank}, its image spans a space of dimension at least four. Theorem~\ref{thm:main} gives a circle of translations preserving $e$. The Fourier coefficient of $e$ at $(0,b^{-1})$ cannot vanish. Otherwise the sine and cosine of $2\pi y/b$ would both have weighted mean zero, and summing \eqref{eq:variance} for them would give $E\leq4\pi^2/b$. Any translation preserving $e$ must then preserve $e^{2\pi i y/b}$. The circle is therefore horizontal, and $e=e(y)$.

\begin{lemma}\label{lem:compress}
Four real first eigenfunctions for the weight $e(y)$ suffice to write the square sum one. Combining them in pairs gives a map whose image spans $\R^4$ and which has the form
\[
 (x,y)\longmapsto (z_0(y),e^{2\pi i x}z_1(y)).
\]
\end{lemma}
\begin{proof}
Expand the first eigenfunctions in Fourier modes in $x$. A term $e^{2\pi i jx}z(y)$ satisfies
\[
 z(y+b)=e^{-2\pi i ja}z(y),\qquad
 -z''+4\pi^2j^2 z=e(y)z .
\]
No mode $|j|\geq2$ can occur. To see this, use $e^{-2\pi i ay/b}|z(y)|$ as the coefficient of a trial function in mode $1$. Its weighted squared norm is unchanged, and its Dirichlet energy is at most $\int_0^b(|z'|^2+4\pi^2(1+a^2/b^2)|z|^2)\dd y$, strictly less than the energy in mode $j$. The trial function has weighted mean zero because it is in mode $1$. This contradicts the variational characterization of the first eigenvalue.

Average $\sum_i U_i^2=1$ over the horizontal circle. The contribution from mode zero is a sum of squares in a space of at most two real periodic solutions of a second-order equation. Diagonalizing the corresponding quadratic form, we can write the sum as $|z_0|^2$, with the real and imaginary parts of $z_0$ in that space.

The pair of modes $1,-1$ contributes a sum of squared moduli of solutions in mode $1$, with constant factors absorbed into the solutions. If $e^{-2\pi i a}$ is nonreal, the real $2\times2$ matrix taking the initial data at $0$ to the data at $b$ has determinant one. Its eigenspace for $e^{-2\pi i a}$ is one-dimensional over $\C$, so the sum is $|z_1|^2$ for one solution. If the multiplier is real, the real solution space has dimension at most two, and the same argument as for mode zero gives $|z_1|^2$.

Thus $|z_0|^2+|z_1|^2=1$. The new map satisfies $-\Delta U=eU$; applying the Laplacian to its squared length shows that its energy density is $e$. Its image spans $\R^4$ by Lemma~\ref{lem:smallrank} and \eqref{eq:strict}. Moreover, $e(y)>0$ for every $y$. If $e$ vanished at some $y$, then both derivatives of $e^{2\pi i x}z_1(y)$ would vanish there, giving $z_1(y)=z_1'(y)=0$. Uniqueness for the ordinary differential equation would give $z_1\equiv0$, contrary to the span of the image.
\end{proof}

\begin{proof}[Completion of the proof of Theorem~\ref{thm:torus}]
In the compressed map $(z_0(y),e^{2\pi ix}z_1(y))$, the real and imaginary parts of $z_0$ are independent by the full span in Lemma~\ref{lem:compress}. They solve the same real second-order equation and have nonzero constant Wronskian, so there is no common zero. The real and imaginary parts of $z_0$ are fixed by the horizontal translations. Its phase depends only on $y$ and winds once, up to sign, around the complementary period by Lemma~\ref{lem:primitive-phase}. Each nonzero real combination has two horizontal circles as its nodal set. Varying the combination recovers the translation orbits.

We apply the linearly full case of Morozov's classification of equivariant maps \cite[Theorem~6 and its proof]{Morozov}. The constant-latitude branch has constant energy density; \eqref{eq:strict} excludes it. In the remaining family $u_{a,b}^{p,q,r}$ the integers $p,q,r$ with $p,q>0$ satisfy $p/q\ge1/2$, $|r+a|/q\le1/2$ and $(r+a)^2+b^2>p^2$. In the case $p/q=1/2$ the zero-mode coordinate lies in a real line, contradicting the full span. Thus $p/q>1/2$. The absolute winding of its phase is $p$ by the model formulas \cite[(7), (10a), (10c) and (11)]{Morozov}. The allowed target isometry preserves the fixed plane of the circle action, and the source conformal automorphism acts on the complementary circle by a translation or a reflection. Neither changes the absolute winding. Hence $p=1$, so $q=1$. The inequality $|r+a|\le1/2$ gives $r=0$, or $r=-1$ at $a=1/2$. The two choices at $a=1/2$ give the same density, since the equations for the roots depend on $r$ only through $|r+a|$ \cite[Proposition~1.1]{Morozov}.

Morozov normalizes the coordinate eigenvalue to $2$, so his metric has density $|dU|^2/2$. This density is an affine function of the square of a Jacobi elliptic sine and hence is even in $y$ \cite[Theorem~5]{Morozov}. Target isometries preserve the density. A conformal automorphism of a flat torus is affine, with orthogonal linear part since it preserves the total flat area. Commuting with horizontal translations forces the linear part to fix $(1,0)$, so the automorphism has the form $(x,y)\mapsto(x+x_0,\pm y+y_0)$. By evenness, its effect on the density is a translation. This applies to every maximizer. The density given by the existence theorem is therefore positive and gives a smooth maximizing metric.
\end{proof}

\appendix

\section{The maximizing weights on Berger spheres}\label{sec:berger-weights}
Let $g_a$ be the metric on the unit $\Sph^3$ obtained by shortening the round Hopf fibers by a factor $a^{-1}$ and leaving horizontal lengths unchanged. Assume $a^2>6$, and use normalized volume for all integrals on $\Sph^3$. Let $U:(\Sph^3,g_a)\to \Sph^2$ be the Hopf map to the unit two-sphere. For $b$ in the open unit ball of $\R^3$, set
\[
  \beta_b=\left(\frac{1-|b|^2}{|U-b|^2}\right)^2.
\]
Thus $\beta_b$ is the area Jacobian of a M\"obius transformation of $\Sph^2$, pulled back by $U$. The Hopf map sends normalized volume to normalized area, so $\int_{\Sph^3}\beta_b=1$.

\begin{theorem}\label{thm:berger-threshold}
Among bounded nonnegative weights of mean one on $(\Sph^3,g_a)$, the largest weighted first eigenvalue is $8$. There is a radius $r_a\in(0,1)$ such that the maximizing weights are, up to equality almost everywhere, precisely the $\beta_b$ with $|b|\le r_a$. The weighted first eigenspace has dimension three for $|b|<r_a$, and dimension five for $|b|=r_a$.

Write $\tau_a=2\operatorname{arctanh}r_a$. Then $\tau_a$ is the unique positive value of $\tau$ for which the lowest eigenvalue of
\begin{equation}\label{eq:berger-scalar}
  -\frac{d}{ds}\left(4s(1-s)\frac{d}{ds}\right)
  +a^2-1+\frac1s
  -\frac{8}{\bigl(\cosh\tau-(2s-1)\sinh\tau\bigr)^2}
\end{equation}
on $0<s<1$ is zero, with form domain $\{f:\int_0^1 [s(1-s)|f'|^2+(1+s^{-1})|f|^2]\,ds<\infty\}$.
\end{theorem}

\begin{proof}
The Hopf map has horizontal dilation $2$. Its coordinate functions have eigenvalue $8$ and $|dU|^2=8$. For a weight $\beta$, the pushforward of $\beta\,dV_{g_a}$ under $U$ has no atoms. Hersch's lemma gives a M\"obius transformation $\phi_b$ for which $F=\phi_b\circ U$ has $\beta$-mean zero. The energy of $F$ is $8$, since $|dF|^2=8\beta_b$. The coordinate Rayleigh inequalities give $\lambda_1(\beta)\le8$. If equality holds, all three coordinates satisfy $-\Delta F_i=8\beta F_i$. Multiplying by $F_i$ and summing gives $\beta=\beta_b$ almost everywhere.

For a weight $\beta_b$, split functions into pullbacks from $\Sph^2$ and functions whose average on each Hopf fiber is zero. Denote the second space by $V$. The splitting is orthogonal for the weighted mass and the Dirichlet form: $\beta_b$ is constant on each fiber, and the Laplacian sends a pullback to the pullback of four times the spherical Laplacian. On the pullback space, conformal invariance of the Dirichlet energy on $\Sph^2$ shows that the first positive eigenvalue remains $8$, with multiplicity three.

Write $S(b)$ for the supremum of the quotient of weighted mass by Dirichlet energy on $V$. This is continuous in $b$, by the Poincar\'e inequality and local uniform continuity of the weights. The calculation below gives $S(0)=1/(a^2+2)<1/8$. Thus the three pullback eigenfunctions remain first for all sufficiently small $b$, including nonzero $b$. Base rotations lift to isometries of the Berger metric, so any such nonzero $b$ gives a two-dimensional orbit of the weight. Theorem~\ref{thm:maximizing-ball}, applied with weights $8\beta_b$, gives the closed ball and the interior multiplicity. At its boundary $S(b)=1/8$.

It remains to identify the first eigenfunctions on $V$. Write the two complex coordinates of $\Sph^3$ as $(\sqrt{s}\,e^{i\varphi_1},\sqrt{1-s}\,e^{i\varphi_2})$. By rotation take the boost toward $s=1$, and set $\tau=2\operatorname{arctanh}|b|$. The weight is
\[
  \beta_\tau(s)=\bigl(\cosh\tau-(2s-1)\sinh\tau\bigr)^{-2}.
\]
For the angular mode $f(s)e^{i(p\varphi_1+q\varphi_2)}$, the energy, with normalized angular measure, is
\[
  \int_0^1\left(4s(1-s)|f'|^2+
  \left[\frac{p^2}{s}+\frac{q^2}{1-s}+(a^2-1)(p+q)^2\right]|f|^2\right)\,ds.
\]
The last term is the change in energy from shortening the Hopf direction. Membership in $V$ means $p+q\ne0$. If $p\ne0$, the potential is bounded below by the potential of $(1,0)$; if $q\ne0$, it is bounded below by that of $(0,1)$. For all sectors other than these two and their conjugates, at least one comparison has a strictly positive uniform gap. At $\tau=0$ these two sectors have the same lowest eigenvalue $a^2+2$: the positive amplitudes $\sqrt{s}$ and $\sqrt{1-s}$ solve the respective ground-state equations. The pullback block begins at $8$, which also verifies the stated unweighted multiplicity.

For $\tau>0$ the $(1,0)$ sector is strictly better. Take the nonnegative ground amplitude of the $(0,1)$ sector and, for each pair $s,1-s$, place the larger value at the point with $s>1/2$. Use the resulting amplitude in the $(1,0)$ sector. The derivative energy is unchanged. The potential contribution can only decrease, since the smaller value of $1/s$ is on the right, and the mass can only increase, since $\beta_\tau$ is strictly increasing. Equality would force the original amplitude to be symmetric. For a positive symmetric amplitude, subtracting its reflected $(0,1)$ equation would identify $1/(1-s)-1/s$ with a constant times $\beta_\tau(s)-\beta_\tau(1-s)$. The former is unbounded at the endpoints and the latter is bounded. Thus equality is impossible.

The lowest eigenvalue in \eqref{eq:berger-scalar} vanishes exactly when $S(\tanh(\tau/2))=1/8$. The unique such value is $\tau=\tau_a$. The scalar ground state is simple. At the crossing its amplitude $f$ gives exactly two real eigenfunctions in $V$, $f(s)\cos\varphi_1$ and $f(s)\sin\varphi_1$. Together with the three from the base, these give multiplicity five.
\end{proof}

\subsection*{AI declaration}
Before using AI on this project, the author had proved a variant of Theorem~\ref{thm:main} and worked out part of its application to homogeneous spaces (Theorem~\ref{thm:homogeneous}). The motivation came from the author's earlier work on common zeros of eigenfunctions in \cite[Section~5]{MukherjeeSahaPreprint}, following \cite{Donnelly,Gichev,Schwartzman}. During a subsequent search for further applications, ChatGPT Plus (GPT-6) drew the author's attention to Morozov's paper \cite{Morozov} and suggested that the orbit bound might force the translation symmetry needed to prove his Conjecture~1.1. The author then worked out the torus application in Theorem~\ref{thm:torus}.

\subsection*{Acknowledgments} The author thanks IIT Bombay for providing ideal working conditions.

\end{document}